\documentclass[11pt]{amsart}

\usepackage[T1]{fontenc}
\usepackage{lmodern}
\usepackage{amsmath,amssymb,amsthm,mathtools}
\usepackage{microtype}
\usepackage[colorlinks=true,linkcolor=blue,citecolor=blue,urlcolor=blue]{hyperref}
\hypersetup{
  pdftitle={Unique Factorization in Power Series Rings and Bayart's Problem},
  pdfauthor={Elad Paran and Thieu N. Vo},
  pdfsubject={Unique factorization in formal power series rings},
  pdfkeywords={unique factorization domains, formal power series, Bayart's problem, LCM-stability}
}
\allowdisplaybreaks[1]

\newtheorem{theorem}{Theorem}[section]
\newtheorem{lemma}[theorem]{Lemma}
\newtheorem{corollary}[theorem]{Corollary}
\DeclareMathOperator{\Frac}{Frac}
\DeclareMathOperator{\ord}{ord}
\DeclareMathOperator{\lc}{lc}

\title[Unique Factorization and Bayart's Problem]{Unique Factorization in Power Series Rings and Bayart's Problem}
\author{Elad Paran}
\author{Thieu N. Vo}
\date{}

\begin{document}

\begin{abstract}
We answer a long-standing question of Bayart from 1973 by proving that if $R[[t]]$
is a unique factorization domain, then so is $R[[t,s]]$.
\end{abstract}

\maketitle

\section{Introduction}

In his 1938 paper on power series rings, Krull \cite{Krull} asked
whether $R[[t]]$ is a unique factorization domain (UFD) whenever
$R$ is a UFD. He proved this for discrete valuation rings with
infinite residue field. In 1961 Buchsbaum \cite{Buchsbaum} and
Samuel \cite[Theorem~2.1]{Samuel} independently proved that if $R$
is a regular Noetherian UFD, then so is $R[[t]]$. Samuel also
gave a two-dimensional Noetherian counterexample to Krull's question.

Many papers in the 1960s and early 1970s addressed the question of
which UFDs $R$ have the property that $R[[t]]$ is a UFD
(see, for example, \cite{Claborn,DanilovDGC,DanilovDGC2,SamuelFrench}).
For complete Noetherian local UFDs, Salmon \cite{Salmon} and Danilov
\cite{Danilov} gave counterexamples in dimension two, while Scheja
\cite[Satz~2]{Scheja} proved that depth at least three suffices.

The problem led beyond power series rings to the more general question
of when unique factorization lifts from $A/(x)$ to $A$
(see \cite{Claborn2}). In the paper containing his counterexample,
Samuel \cite[\S6]{Samuel} also asked whether every local hypersurface of dimension
at least four with an isolated singularity is a UFD. Grothendieck
\cite[Exp.~XI, Cor.~3.14]{SGA2} proved a stronger form of Samuel's
conjecture \cite[\S6]{SamuelFrench}. He showed that a Noetherian local
complete intersection $A$ is a UFD if $A_{\mathfrak p}$ is a UFD for
every prime $\mathfrak p$ of height at most three.

The theorem of Buchsbaum and Samuel can be iterated, since $R[[t]]$
is again regular. In 1973 Bayart \cite[p.~449]{Bayart} asked whether
one can pass from one variable to two in general, without regularity.
If $R[[t]]$ is a UFD, must $R[[t,s]]$ also be a UFD?
Bayart returned to this question in \cite[\S II.1, pp.~408--409]{BayartI},
where he observed that the answer is affirmative for complete
Noetherian local rings.

In their surveys of open problems, D.~D.~Anderson
\cite[Problem~16, p.~365]{Anderson} and Gilmer
\cite[Question~UF1, pp.~408--409]{Gilmer} both listed Bayart's
question alongside Landweber's problem on power series over polynomial
rings in infinitely many variables. Jones and Paran \cite[\S7, p.~22]{JP}
solved Landweber's problem and noted that Bayart's question was still open.

An affirmative answer to Bayart's problem for Noetherian rings was
recently given in \cite{Tran}. In \cite{Paran} the problem was
considered for arbitrary coefficient rings. It was shown there that
if $R[[t]]$ is a UFD and $f\in R[[t,s]]$ is irreducible with constant
term associated to $p^m$, where $p\in R$ is prime, then $f$ is prime
for $1\leq m\leq 3$, and also for $m=4$ if $R$ contains $\mathbb Q$.

In this paper we give an affirmative answer to Bayart's problem in
general. As in \cite{Paran}, we substitute powers of one variable
for $t$ and $s$. We give the argument in full.

\begin{theorem}\label{th:main}
Let $R$ be a commutative ring with identity. If $R[[t]]$ is a UFD,
then so is $R[[t,s]]$.
\end{theorem}

Our proof is based on the following result concerning the ring in
one variable.

\begin{theorem}\label{th:height}
Let $A=R[[t]]$ be a UFD and let $p\in R$ be prime. Then the ideal
$(p,t)$ of $A$ has height two and $A_{(p,t)}$ is a regular Noetherian
local ring.
\end{theorem}

We know of no earlier explicit conjecture in this generality.
Krull \cite[\S1]{Krull} proved that in a power series ring in
finitely many variables over a principal ideal domain, a nonzero prime
ideal has height one if the initial forms of its nonzero elements
have a common nonunit factor. The initial form is the first nonzero
homogeneous part.

For a UFD $R$, the one-variable statement is equivalent to
$\operatorname{ht}(p,t)=2$ for every prime element $p\in R$.
Indeed, if $(0)\ne P\subsetneq(p,t)$ is prime, then $t\notin P$,
since $pR$ has height one. Dividing each nonzero series in $P$ by
the highest power of $t$ dividing it, we see that $p$ divides all
initial forms. Conversely, a common prime factor of the initial
forms of a nonzero prime $P$ is, up to associates, either $t$ or
some prime $p\in R$. Thus $P=(t)$ or $P\subsetneq(p,t)$.

For Noetherian $R$ the result follows at once from Krull's height
theorem.\footnote{For $A$ regular Noetherian and, more generally,
for $A$ locally factorial, Noetherian and Cohen--Macaulay, Claborn
\cite[Lemma~2]{Claborn}, \cite[Lemma~4]{Claborn2} proved that
$I+(t)$ is unmixed of height two if $I$ is unmixed of height one
and $I:t=I$. Here one takes $I=pA$.}
Doering and Lequain \cite[Proposition]{DL} proved more generally
that for any prime $\mathfrak p$ of a Noetherian domain $R$,
$R[[t]]_{\mathfrak p+(t)}$ and $R_{\mathfrak p}[[t]]$ have the same
possible lengths of maximal chains of primes. For $\mathfrak p=pR$
the latter ring is regular local of dimension two. The comparison can
fail even for locally Noetherian domains \cite[p.~591]{DL}.

Let $\mathfrak p$ be a height-one prime of a Krull domain $R$.
Then $\mathfrak p[[t]]$ has height one by Gilmer and Heinzer
\cite[Theorem~2]{GH} and is adjacent to $\mathfrak p+(t)$ by
\cite[Proposition~2.2]{ADFK}. Thus
$(0)\subsetneq\mathfrak p[[t]]\subsetneq\mathfrak p+(t)$ is a
saturated chain, so $\mathfrak p+(t)$ has height two if $R[[t]]$
is catenary. We prove in Section~\ref{sec:height} that
$R[[t]]_{\mathfrak p+(t)}$ is a two-dimensional regular Noetherian
local ring whenever its divisor class group is countable or of
bounded exponent.

For comparison, Heinzer, Rotthaus and Wiegand \cite[Theorem~4.1]{HRW}
constructed a local UFD $D$ of dimension three with maximal ideal
$(x,y)$, $D/xD$ a DVR and $x$-adic completion $k[y]_{(y)}[[x]]$
for a field $k$.

Here is the idea of the proof in the factorial case. A prime of
height at least two properly contained in $(p,t)$ would yield a
prime element $q$ with $q(0)=p^m b$, $m>0$, $p\nmid b$, such that
$b/t$ is almost integral over $R[[t]]/(q)$. For a sufficiently large
prime number $\ell$, put $M=\ell(\ell+1)/2$ and consider
\[
             \prod_{i=1}^{\ell}(Z-t^i)-tb^M .
\]
A determinant calculation in Section~\ref{sec:bound} bounds the
number of distinct roots in $\Frac(R[[t]]/(q))$ by $m$. On the other
hand, almost integrality gives $\ell$ distinct roots in this field.

Theorem~\ref{th:height} also applies to a question of Condo.
An extension of domains $R\subseteq B$ is \emph{LCM-stable} if
\[
            (aR\cap bR)B=aB\cap bB\qquad(a,b\in R).
\]
Condo \cite[p.~2333]{Condo} asked when this property passes to
$R[[t]]\subseteq B[[t]]$. For $R$ Dedekind he proved that the latter
extension is LCM-stable for every $B$ \cite[Theorem~2.5]{Condo}.
Maaref and Benhissi \cite[pp.~39, 50]{MB} asked about Krull domains.

\begin{corollary}\label{cor:lcm}
Let $R\subseteq B$ be an LCM-stable extension of domains. If $R[[t]]$
is a UFD, then $R[[t]]\subseteq B[[t]]$ is LCM-stable.
\end{corollary}

In particular, $R[[t]]\subseteq R_{(p)}[[t]]$ preserves greatest
common divisors for every prime element $p$ of $R$. We use this
fact and the substitutions $t=u^N$, $s=u^{N+1}$ in
Section~\ref{sec:main} to prove Theorem~\ref{th:main}.

\section{A bound on the number of roots}\label{sec:bound}

Let $R$ be a Krull domain, $\mathfrak p$ a height-one prime of $R$
and $V=R_{\mathfrak p}$, with normalized valuation $v$. Put
\[
 A=R[[t]],\qquad \mathfrak m=\mathfrak p+(t),\qquad L=A_{\mathfrak m}.
\]
Then $A$ and $L$ are Krull domains \cite{GH}. The constant term map
$A\to R$ induces $L\to V$, denoted by $f\mapsto f_0$.

For $e\ge1$, the condition $e\operatorname{Cl}(L)=0$
means that for each height-one prime $H$ of $L$ there is an element
with divisor $eH$. For a UFD we take $e=1$.

\begin{lemma}\label{lem:length}
Let $W$ be a one-dimensional Noetherian local domain and $u$ a
nonzero nonunit of $W$. Let $E$ be a finite free $W$-algebra of
rank $n$ containing an element $z$ with $z^n\in uE^\times$.
If $E$ has a nonzero ideal of $W$-rank $j<n$, then
\[
                  n\mid j\,\operatorname{length}_W(W/uW).
\]
\end{lemma}

\begin{proof}
Let $J$ be such an ideal and write $\lambda=\operatorname{length}_W$.
Since $z$ is a nonzerodivisor and $z^nJ=uJ$,
\[
 \lambda(J/uJ)=\sum_{i=0}^{n-1}\lambda(z^iJ/z^{i+1}J)
              =n\lambda(J/zJ).
\]
Choose a free submodule $W^j\subseteq J$ of full rank.
Then $D=J/W^j$ has finite length since it is finite and torsion. Reducing modulo $u$ gives
\[
 0\longrightarrow (0:_D u)\longrightarrow (W/uW)^j
 \longrightarrow J/uJ\longrightarrow D/uD\longrightarrow0 .
\]
Multiplication by $u$ on $D$ has kernel and cokernel of equal length,
so
$\lambda(J/uJ)=j\lambda(W/uW)$.
\end{proof}

\begin{lemma}\label{lem:bound}
Suppose that $e\operatorname{Cl}(L)=0$ for some integer $e\ge1$.
Let $q\in A\setminus\mathfrak p[[t]]$ with $q_0\ne0$ and
$m=v(q_0)>0$. Let $Q$ be a height-one prime of $L$ containing $q$,
and let $b\in R\setminus\mathfrak p$. For every prime number
$\ell>\ord_t(q\bmod\mathfrak p)$, the polynomial
\[
        P(Z)=\prod_{i=1}^{\ell}(Z-t^i)-tb^M,\qquad
        M=\ell(\ell+1)/2,
\]
has at most $em$ distinct roots in $\Frac(L/Q)$.
\end{lemma}

\begin{proof}
Put $B_0=A[Z]/(P)$ and write $z$ for the image of $Z$.
Since $B_0/tB_0=R[Z]/(Z^\ell)$ and $B_0$ is $t$-adically complete,
$1+z$ is a unit. Put
\[
                  T=\frac{t}{1+z},\qquad t=T(1+z).
\]
Then $B_0$ is free over $R[[T]]$ with basis $1,z,\ldots,z^{\ell-1}$.
Indeed, multiplication by $T^i$ identifies $B_0/TB_0$ with
$T^iB_0/T^{i+1}B_0$, since $T$ is associated to the nonzerodivisor
$t$. Thus the asserted basis gives an isomorphism modulo every
$T^n$, hence in the limit.

Put $C=R[[T]]_{\mathfrak p+(T)}$ and
$B=(B_0)_{(\mathfrak p,t,z)}$. The ideal $(\mathfrak p,t,z)$ is
the unique prime over $\mathfrak m$ and over $\mathfrak p+(T)$,
since $tB_0=TB_0$ and $B_0/tB_0=R[Z]/(Z^\ell)$. Hence
\[
 B=B_0\otimes_A L=B_0\otimes_{R[[T]]}C.
\]
In particular $B$ is free of rank $\ell$ over both $L$ and $C$.
Let $\Delta$ be the determinant over $C$ of multiplication by $q(t)$
on $B$. Reduction modulo $T$ gives
\begin{equation}\label{eq:delta}
                    \Delta_0=q_0^\ell,\qquad v(\Delta_0)=m\ell.
\end{equation}

We first prove that
\begin{equation}\label{eq:weightp}
   g\mid\Delta\ \text{in }V[[T]]\quad\Longrightarrow\quad
                        \ell\mid v(g_0).
\end{equation}
The denominators defining $C$ have unit constant term in $V$, so
$C\subseteq V[[T]]$. Since $V[[T]]$ is a regular local UFD,
it suffices to take $g$ prime. Put
\[
             W=V[[T]]/(g),\qquad E=B\otimes_C W.
\]
Then $W$ is a one-dimensional Noetherian local domain and $T\ne0$
in $W$, since $g_0\ne0$. In $E$ we have
\[
 z^\ell=T(1+z)\left(b^M-
           \frac{\prod_{i=1}^{\ell}(z-t^i)-z^\ell}{t}\right)
         \in TE^\times.
\]
Indeed, the fraction denotes a polynomial in $t,z$ with zero
constant term. Modulo $T$, $z$ is nilpotent and $b$ is a unit.
Also $T$ belongs to the Jacobson radical of $E$ by finiteness over $W$.

Write $D=\ord_t(q\bmod\mathfrak p)$ and $q(t)=\sum q_it^i$.
In the basis $1,z,\ldots,z^{\ell-1}$,
\[
 q(t)\equiv\sum_{i=0}^{D}q_i T^i(1+z)^i\pmod{T^{D+1}B}.
\]
As $D<\ell$, the coefficient of $z^D$ is $T^D(q_D+Th)$ for some
$h\in C$. Its image in $W$ is nonzero since $q_D$ is a unit of
$V$. Thus the ideal $q(t)E$ has positive rank $j$ over $W$, and
$j<\ell$ since $\Delta=0$ in $W$. Lemma~\ref{lem:length} gives
\[
       \ell\mid j\,\operatorname{length}_W(W/TW)=jv(g_0).
\]
Since $\ell$ is prime, this proves \eqref{eq:weightp}.

Write $\operatorname{div}_C(\Delta)=\sum_H n_H H$. Since $C\cong L$,
choose $g_H\in C$ with divisor $eH$ for each $H$ occurring in this
sum. Thus
\[
        \Delta^e=u\prod_H g_H^{n_H},\qquad u\in C^\times.
\]
Each $g_H$ has nonunit constant term in $V$, and every prime factor
of $g_H$ in $V[[T]]$ divides $\Delta$. By \eqref{eq:delta} and
\eqref{eq:weightp},
\begin{equation}\label{eq:count}
        em\ell=\sum_H n_H v((g_H)_0)\ \ge\ \ell\sum_H n_H .
\end{equation}

Finally put $k=\Frac(L/Q)$. Each distinct root of $P$ in $k$ gives a
distinct prime $\mathfrak q$ of $B$ over $Q$, by evaluation in
$B\otimes_L k=k[Z]/(P)$. By incomparability for $L\subseteq B$ and
going down for the free extension $C\subseteq B$,
\[
   \operatorname{ht}(\mathfrak q\cap C)
       \le \operatorname{ht}\mathfrak q\le\operatorname{ht}Q=1.
\]
Since $0\ne\Delta\in qB\cap C$ by Cayley--Hamilton,
$\mathfrak q\cap C$ is one of the primes $H$ above.
For each $H$ the number of these primes over $H$ is at most
\[
  \operatorname{length}_{C_H}\big((B/qB)\otimes_C C_H\big)
       =v_H(\Delta)=n_H.
\]
Indeed, the corresponding maximal ideals give a surjection onto the
product of their residue fields, and the equality follows by Smith
normal form over the DVR $C_H$. Now apply \eqref{eq:count}.
\end{proof}

\section{The height theorem}\label{sec:height}

\begin{theorem}\label{th:strong}
Let $R$ be a Krull domain, $\mathfrak p$ a prime of height one,
$A=R[[t]]$ and $L=A_{\mathfrak p+(t)}$. The following are equivalent.
\begin{enumerate}
\item[\rm (i)] $\operatorname{Cl}(L)$ has bounded exponent.
\item[\rm (ii)] $\operatorname{ht}(\mathfrak p+(t))=2$.
\item[\rm (iii)] $L$ is a two-dimensional regular Noetherian local ring.
\item[\rm (iv)] $L$ is a UFD.
\end{enumerate}
\end{theorem}

\begin{proof}
(i) $\Rightarrow$ (ii). Retain the notation of Section~\ref{sec:bound}.
Since $(0)\subsetneq(t)\subsetneq\mathfrak m$, it suffices to exclude
a prime $P\subsetneq\mathfrak m$ of height at least two. Suppose such
a $P$ exists. Then $t\notin P$, since $\mathfrak p$ has height one.
Choose $q\in P$ with
\[
 m=v(q_0)=\min\{v(f_0)\mid f\in P,\ f_0\ne0\}.
\]
This is possible since $P\not\subseteq(t)$, and $m>0$.
We may assume $q\notin\mathfrak p[[t]]$. If necessary,
replace $q$ by $q+tf$ for some $f\in P\setminus\mathfrak p[[t]]$,
using $\operatorname{ht}\mathfrak p[[t]]=1$. If $A$ is a UFD we may
now replace $q$ by a prime factor in $P$, which still attains the
minimum $m$ and lies outside $\mathfrak p[[t]]$.

Choose $b\in R\setminus\mathfrak p$ such that $b/q_0\in R_{\mathfrak r}$
at every height-one prime $\mathfrak r\ne\mathfrak p$. It suffices
to take a product of sufficiently high powers of elements of
$\mathfrak r\setminus\mathfrak p$ for the finitely many such
$\mathfrak r$ containing $q_0$. For $f\in P$ we have
\[
 d=\frac{bf_0}{q_0}\in\bigcap_{\operatorname{ht}\mathfrak r=1}
          R_{\mathfrak r}=R,\qquad bf-dq\in tA\cap P=tP.
\]
If $\mathfrak p=pR$ we simply take $b=q_0/p^m$.

Let $Q\subsetneq PL$ be a height-one prime of $L$ containing $q$.
Such a $Q$ exists since $qL$ is a finite intersection of symbolic
powers of height-one primes.

Choose $r_0\in P\setminus Q$. By the preceding calculation we can
choose $r_i\in P$ inductively so that
\[
             tr_{i+1}\equiv br_i\pmod{qA}.
\]
Thus $t^ir_i\equiv b^ir_0\pmod{qA}$. Since $q_0\ne0$ we have
$qA:t=qA$, so cancellation of $t^{i+j}$ gives
\begin{equation}\label{eq:products}
             r_ir_j\equiv r_0r_{i+j}\pmod{qA}.
\end{equation}

Put $k=\Frac(L/Q)$, write bars for images in $k$, and set
$c=\bar r_0\ne0$. In particular $c(\bar b/\bar t)^i=\bar r_i$
for all $i$. Define the additive maps
\[
\begin{aligned}
 \theta\colon \mathbb Z[X]&\longrightarrow A,
 &\sum_i a_iX^i&\longmapsto \sum_i a_i r_i,\\
 \Phi\colon\mathbb Z[X][[t]]&\longrightarrow k,
 &\sum_n f_n(X)t^n&\longmapsto c^{-1}\overline{\sum_n \theta(f_n)t^n}.
\end{aligned}
\]
The sum under the bar is taken in $A$. By \eqref{eq:products},
$\theta(f_i)\theta(g_j)-r_0\theta(f_ig_j)=qh_{ij}$ for some $h_{ij}\in A$.
Thus the difference of the corresponding Cauchy products is
$q\sum_{i,j}h_{ij}t^{i+j}\in qA$. Hence $\Phi$ is a ring homomorphism
with
$\Phi(t)=\bar t$ and $\Phi(X)=\bar b/\bar t$.

Choose a prime $\ell>\max\{em,\ord_t(q\bmod\mathfrak p)\}$.
With $M=\ell(\ell+1)/2$, put
\[
             F(Z)=\prod_{j=1}^{\ell}(Z-t^j)-t^{M+1}X^M\in\mathbb Z[X][[t]][Z].
\]
For $1\le i\le\ell$ set $d_i=\sum_{j=1}^\ell\min(i,j)\le M$.
Then
\[
 t^{-d_i} F(t^iY)\equiv(-1)^{i-1}Y^{\ell-i}(Y-1)\pmod t .
\]
Write $F_i(Y)=t^{-d_i}F(t^iY)$. Since $F_i'(1)\equiv\pm1\bmod t$,
starting with $U=1$ we can solve successively for the coefficients
of $U_i\in1+t\mathbb Z[X][[t]]$ with $F_i(U_i)=0$. Indeed, for
$n\ge1$ and $U\equiv1\bmod t$,
\[
   F_i(U+a t^n)\equiv F_i(U)+(-1)^{i-1}a t^n\pmod{t^{n+1}}.
\]
Thus $F(t^iU_i)=0$. For $i<j$ the difference
$t^iU_i-t^jU_j=t^i(U_i-t^{j-i}U_j)$ is $t^i$ times a unit.
Since $\bar t\ne0$, the $\ell$ images $\Phi(t^iU_i)$ are distinct.
But
\[
       \Phi(F)=\prod_{j=1}^{\ell}(Z-\bar t^j)-\bar t\,\bar b^M,
\]
contrary to Lemma~\ref{lem:bound}. This proves (ii).

(ii) $\Rightarrow$ (iii). Let $\pi\in L$ map to a uniformizer
of the DVR $L/tL=V$. Since $\dim L=2$, the only prime ideal of $L$
of height at least two is $\mathfrak mL=(t,\pi)L$. Thus $L$ is
Noetherian by the Mori--Nishimura theorem
\cite[Theorem~4.10.7]{SH}. As $\mathfrak mL$ is generated by two
elements, $L$ is regular.

(iii) $\Rightarrow$ (iv) follows from \cite[Tag~0AG0]{Stacks},
and (iv) $\Rightarrow$ (i) is immediate.
\end{proof}

\begin{proof}[Proof of Theorem~\ref{th:height}]
If $A=R[[t]]$ is a UFD, so is $R$. Indeed, $aA\cap R=aR$ for $a\in R$,
so $R$ satisfies the ascending chain condition on principal ideals.
An irreducible element of $R$ remains irreducible in $A$ by taking
constant terms, hence is prime in $A$ and in $R$. Now
$A_{(p,t)}$ is a UFD, so Theorem~\ref{th:strong} applies to
$\mathfrak p=pR$.
\end{proof}

\begin{corollary}\label{cor:card}
With the notation of Theorem~\ref{th:strong}, either $L$ is a UFD or
\[
               |e\operatorname{Cl}(L)|\ge |R/\mathfrak p|^{\aleph_0}
               \qquad\text{for every integer } e\ge1.
\]
In particular, a countable divisor class group of $L$ is trivial.
\end{corollary}

\begin{proof}
Write $\kappa=|R/\mathfrak p|^{\aleph_0}$ and suppose
$|e\operatorname{Cl}(L)|<\kappa$. The only use of
$e\operatorname{Cl}(L)=0$ in the proof of (i) $\Rightarrow$ (ii)
was to obtain $\sum_H n_H\le em$ in \eqref{eq:count}.
We prove this bound under the weaker hypothesis.

Keep the notation of Lemma~\ref{lem:bound}, put $D'=V[[T]]$ and
let $\pi$ be a uniformizer of $V$.
By \eqref{eq:delta} and \eqref{eq:weightp}, $\Delta$ has at most
$m$ prime factors in $D'$, counted with multiplicities. Neither
$T$ nor $\pi$ divides $\Delta$. Indeed, $\Delta_0\ne0$, and in
$B\otimes_C(D'/\pi D')$ the element $q(t)$ is $t^D$ times a unit.
Since $t=T(1+z)$, taking determinants gives
$\Delta\bmod\pi=T^{D\ell}\cdot\text{unit}$.

Each prime $H$ in $\operatorname{div}_C(\Delta)$ satisfies
$HD'\subseteq gD'$ for some prime factor $g$ of $\Delta$.
Indeed $HD'$ is proper since $C\to D'$ is local. If no such $g$
exists, $HD'$ is primary to the maximal ideal, so $T^r\in HD'$
for some $r$. But $C/T^{r+1}C=D'/T^{r+1}D'=V[T]/(T^{r+1})$.
Thus $T^r(1-Ta)\in H$ for some $a\in C$, whence $T\in H$,
contradicting $\Delta_0\ne0$.

Let $U\subset R$ be a system of representatives of $R/\mathfrak p$.
Consider the $\kappa$ automorphisms of $C$ and $D'$ given by
\[
           \psi(T)=T+\sum_{i\ge2}\epsilon_iT^i,\qquad
           \epsilon_i\in U.
\]
For a prime $g$ of $D'$ associated to neither $T$ nor $\pi$,
only finitely many $\psi$ satisfy $g\mid\psi(\Delta)$.
Indeed, in $W=D'/gD'$ the elements $\psi(T)$ are distinct, since
their pairwise differences are powers of $T$ times units of $D'$. Each such
divisibility gives a root of $\Delta(X)$ in $TW$. For $r$ distinct
roots $a_i$ the product $\prod_{i=1}^r(X-a_i)$ divides $\Delta(X)$
in $W[[X]]$, by successive division since $W$ is a $T$-adically
complete domain \cite[Tag~00MA]{Stacks}. Reducing modulo the maximal ideal gives
$r\le\ord_X(\Delta(X)\bmod\pi)$.

Since the set of $H$ is finite, the tuples $(e[\psi(H)])_H$ take
fewer than $\kappa$ values. Choose an infinite family with the same
tuple. Fix $\psi_1$ in this family. Each prime factor of $\psi_1(\Delta)$
divides only finitely many of the $\psi(\Delta)$. Thus we can choose
$\psi_2$ in the family so that, for $\sigma=\psi_1^{-1}\psi_2$,
\[
 e[H]=e[\sigma(H)]\quad\text{for all }H,\qquad
 \gcd_{D'}(\Delta,\sigma(\Delta))=1.
\]

Put $C_1=C[1/\sigma(\Delta)]$, $D_1=D'[1/\sigma(\Delta)]$.
For each $H$ choose $g_H\in\Frac(C)$ with divisor $eH-e\sigma(H)$.
Then $g_H\in HC_1$ since $\sigma(\Delta)\in\sigma(H)$.
Moreover, $g_H\in gD_1$ for the prime $g$ above, and
$g\nmid\sigma(\Delta)$. Thus
\[
    \Delta^e=u\prod_Hg_H^{n_H},\qquad
    u\in C_1^\times,\quad g_H\notin D_1^\times .
\]
Counting prime factors in the UFD $D_1$ gives $\sum_H n_H\le em$.
The proof of Theorem~\ref{th:strong} now gives (ii), hence (iv).
\end{proof}

In Theorem~\ref{th:height}, put $L=A_{(p,t)}$, $V_p=R_{(p)}$ and
$E=V_p[[t]]$. The equality $\operatorname{ht}(p,t)=2$ is equivalent
to LCM-stability of $A\subseteq E$. Indeed, if $\dim L=2$, then
$L$ is Noetherian by Theorem~\ref{th:strong}. Since
$L/t^nL=V_p[t]/(t^n)$, $E$ is the $t$-adic completion of $L$.
Thus $A\to L\to E$ is flat \cite[Tag~00MB]{Stacks}, as Samuel
\cite[\S3, pp.~4--5]{Samuel} observed for Noetherian $R$.
Flatness preserves intersections of two principal ideals.

Conversely, assume $A\subseteq E$ is LCM-stable. If $a,b\in A$
are nonzero and relatively prime with $a/b\in E$, then
\[
  a\in aE\cap bE=abE\quad\Longrightarrow\quad b\in E^\times
       \quad\Longrightarrow\quad b\notin(p,t).
\]
Thus $\Frac(A)\cap E=L$ (cf.~\cite[proof of Lemma~5]{MB}).
Since $V_p[t]\subseteq\Frac(A)\subseteq\Frac(E)$, it follows from
Valabrega's theorem \cite[Proposition~3]{Valabrega} that $L$ is a
two-dimensional regular local ring.

\begin{proof}[Proof of Corollary~\ref{cor:lcm}]
If $D\subseteq E$ are domains and $D$ is a UFD, LCM-stability
amounts to the following condition for coprime nonzero $a,b\in D$.
\begin{equation}\label{eq:lcm}
   h\in\Frac(E),\quad ah,bh\in E\quad\Longrightarrow\quad h\in E .
\end{equation}
Indeed, $ah,bh\in E$ if and only if $abh\in aE\cap bE$, so
\eqref{eq:lcm} is equivalent to $aE\cap bE=abE$. The general case
follows by cancelling a gcd in $D$.

Put $A=R[[t]]$ and $C=B[[t]]$. If $R$ is a field, $A$ is a DVR
and each coprime pair contains a unit. Otherwise $R$ is a UFD by
the proof of Theorem~\ref{th:height}. For each prime element $p$ of $R$
put $T_p=(R\setminus pR)^{-1}B$. We claim that
\[
                    B=\bigcap_p T_p .
\]
For $z\in\bigcap_p T_p$ the ideal $I=\{a\in R\mid az\in B\}$
is contained in no $pR$. Choose $0\ne a\in I$. By prime avoidance
there is a nonzero $b\in I$ divisible by none of the prime factors
of $a$. Since $az,bz\in B$, \eqref{eq:lcm} for $R\subseteq B$
gives $z\in B$.

Let $f,g\in A$ be nonzero and relatively prime, and suppose that
$h\in\Frac(C)$ satisfies $fh,gh\in C$. We may assume $f(0)\ne0$,
so $h=(fh)/f\in\Frac(B)[[t]]$. Fix $p$. Since $w(0)\in T_p^\times$ for $w\in A\setminus(p,t)$,
we have $L=A_{(p,t)}\subseteq T_p[[t]]$. By Theorem~\ref{th:height},
$\dim L=2$. Since $\gcd_L(f,g)=1$, no height-one prime of $L$
contains $(f,g)L$. Thus either $(f,g)L=L$ or
$\sqrt{(f,g)L}=(p,t)L$. In either case, for some $n\ge0$,
\[
   t^n\in(f,g)L,\qquad t^nh\in(fh,gh)T_p[[t]]\subseteq T_p[[t]] .
\]
Thus $h\in T_p[[t]][1/t]\cap\Frac(B)[[t]]=T_p[[t]]$. Intersecting
over $p$ gives $h\in B[[t]]$, as required by \eqref{eq:lcm}.
\end{proof}

\begin{corollary}\label{cor:gcd}
Let $A=R[[t]]$ be a UFD, $p$ a prime element of $R$, $V_p=R_{(p)}$
and $K=\Frac(R)$. Both of the following inclusions preserve greatest
common divisors.
\[
     A\subseteq V_p[[t]],\qquad V_p[[t,s]]\subseteq K[[t,s]] .
\]
\end{corollary}

\begin{proof}
In a UFD $D$ we have $aD\cap bD=(ab/\gcd_D(a,b))D$ for $a,b\ne0$.
Thus an extension of UFDs is LCM-stable if and only if it preserves
gcds.
The localizations $R\subseteq V_p$ and $V_p\subseteq K$ are
LCM-stable. Corollary~\ref{cor:lcm} gives the first assertion and
shows that $V_p[[t]]\subseteq K[[t]]$ is LCM-stable. Applying it
once more gives the second assertion, since $V_p[[t]]$ and
$V_p[[t,s]]$ are regular local UFDs.
\end{proof}

\section{Proof of Theorem~\ref{th:main}}\label{sec:main}

Assume that $R[[t]]$ is a UFD and retain the notation $V_p$ and $K$
of Corollary~\ref{cor:gcd}. We let $p$ run through a set of
representatives of the prime elements of $R$ up to associates.
Let $u$ be a new indeterminate, so that $R[[u]]\cong R[[t]]$.
For a domain $D$ and $N\ge1$ put
\[
 \sigma_N\colon D[[t,s]]\longrightarrow D[[u]],\qquad
 t\longmapsto u^N,\quad s\longmapsto u^{N+1}.
\]
Order the monomials $M=t^is^j$ by the pairs $(i+j,j)$ in increasing
lexicographic order. Write $[M]h$ for the coefficient of $M$ in $h$,
and $\operatorname{lm}(h)$, $\lc(h)$ for the least monomial of $h\ne0$
and its coefficient. Both are multiplicative. Put $w_N(M)=N(i+j)+j$.
The weights
in degree $r$ range from $Nr$ to $Nr+r$. Thus for $N>\deg M$,
\begin{equation}\label{eq:weight}
 L<M\ \Longleftrightarrow\ w_N(L)<w_N(M),\qquad
 [u^{w_N(M)}]\sigma_N(h)=[M]h .
\end{equation}
For $\sigma_N(h)\ne0$ put
$\rho_N(h)=u^{-\ord_u\sigma_N(h)}\sigma_N(h)$. Then
\[
 \rho_N(hh')=\rho_N(h)\rho_N(h'),\qquad
 \rho_N(h)(0)=\lc(h)\quad(N>\deg\operatorname{lm}(h)).
\]

\begin{lemma}\label{lem:curves}
Let $V$ be a DVR and let $a,b\in V[[t,s]]$ be nonzero and relatively
prime. For all sufficiently large $N$, $\rho_N(a)$ and $\rho_N(b)$
are defined and relatively prime in $V[[u]]$.
\end{lemma}

\begin{proof}
By \eqref{eq:weight} both images are defined for all large $N$.
Suppose that a prime $\pi$ divides both. Then $\pi$ is not associated
to $u$. Put $B=V[[t,s]]$ and $P=\sigma_N^{-1}(\pi V[[u]])$. We have
\[
  (a,b,s^N-t^{N+1})\subseteq P,\qquad t\notin P.
\]
No height-one prime of the UFD $B$ contains $(a,b)$. Since $B$ is
local of dimension three and $P$ is not maximal,
\[
  2\le\operatorname{ht}P<3,\qquad P\in\operatorname{Min}_B(a,b).
\]
There are only finitely many such $P$ since $B$ is Noetherian.
If $P$ occurs for $N<N'$, then in $\Frac(B/P)$,
\[
  (s/t)^N=t=(s/t)^{N'}\quad\Longrightarrow\quad
  (s/t)^{N'-N}=1\quad\Longrightarrow\quad t^{N'-N}=1.
\]
This contradicts $t\in\mathfrak m_{B/P}$.
\end{proof}

Write
\[
 S=R[[t,s]],\qquad B_p=V_p[[t,s]],\qquad C=K[[t,s]],\qquad I=(t,s).
\]

\begin{lemma}\label{lem:units}
Let $\alpha_p\in 1+IC$ for each prime $p$ of $R$. Suppose that for
every sufficiently large $N$ there is a $z_N\in1+uK[[u]]$ such that
\[
        z_N/\sigma_N(\alpha_p)\in1+uV_p[[u]]\qquad\text{for all }p .
\]
Then there is a $z\in1+IC$ such that $z/\alpha_p\in1+IB_p$ for all $p$.
\end{lemma}

\begin{proof}
We successively remove the nonconstant monomials of $\alpha_p$ in the
order defined above. Suppose the coefficients at $1<L<M$ are zero
for all $p$. Take $N>\deg M$ satisfying the hypothesis. With
$w=w_N(M)$, $a_p=[M]\alpha_p$ and $W_p=z_N/\sigma_N(\alpha_p)$,
\eqref{eq:weight} gives
\[
 z_N=\sigma_N(\alpha_p)W_p\equiv W_p+a_pu^w\pmod{u^{w+1}}.
\]
Thus $c=[u^w]z_N$ satisfies $b_p=a_p-c=-[u^w]W_p\in V_p$.
Make the replacements
\[
 \alpha_p\longleftarrow\frac{\alpha_p}{(1+cM)(1+b_pM)},\qquad
 z_j\longleftarrow\frac{z_j}{1+c\sigma_j(M)}
\]
for every $p$ and every sufficiently large $j$. The coefficient
at $M$ becomes zero, earlier coefficients are unchanged and the
quotient $z_j/\sigma_j(\alpha_p)$ is multiplied by the integral unit
$1+b_p\sigma_j(M)$. Hence the hypothesis is preserved.
The products of the factors $1+cM$ and $1+b_pM$ converge $I$-adically
to $z\in1+IC$ and $\varepsilon_p\in1+IB_p$, respectively, with
$\alpha_p=z\varepsilon_p$ for the original $\alpha_p$.
\end{proof}

\begin{proof}[Proof of Theorem~\ref{th:main}]
If $R$ is a field then $S$ is regular local, hence a UFD.
Suppose that $R$ is not a field, and let $0\ne f,g\in S$.
The rings $B_p$ and $C$ are regular local
UFDs. Choose $h_p=\gcd_{B_p}(f,g)$ and write $f=h_pa_p$, $g=h_pb_p$.

By Corollary~\ref{cor:gcd}, $h_p$ is also a gcd of $f,g$ in $C$.
Hence the series $h_p$ are associates in $C$, and the same holds
for the $a_p$ and for the $b_p$. In particular, their respective
least monomials are independent of $p$.

Take $N$ larger than the degrees of these three monomials. For
$p\nmid\lc(f)$ we have
\[
  \rho_N(a_p)(0)=\lc(a_p)\in V_p^\times,
  \qquad \text{since }\lc(h_p)\lc(a_p)=\lc(f).
\]
For the finitely many $p\mid\lc(f)$ apply Lemma~\ref{lem:curves}
to $a_p,b_p$. Thus, for all sufficiently large $N$ and every $p$,
\[
 \gcd_{V_p[[u]]}(\rho_N(a_p),\rho_N(b_p))=1 .
\]
Let $h_N=\gcd_{R[[u]]}(\rho_N(f),\rho_N(g))$. By Corollary~\ref{cor:gcd}
and the multiplicativity of $\rho_N$,
\[
 h_N V_p[[u]]=\rho_N(h_p)V_p[[u]],\qquad
 h_N(0)V_p=\lc(h_p)V_p .
\]
Thus the $h_N(0)$ are associates in $R$. Fix one of them, $d$.
Multiplying by units of $R$ and $V_p$, respectively, we may assume
$h_N(0)=\lc(h_p)=d$ for all large $N$ and all $p$.
Fix $H=h_{p_0}$ for one $p_0$ and put $\alpha_p=h_p/H\in1+IC$.
Then $\rho_N(h_p)=\rho_N(H)\sigma_N(\alpha_p)$, so
\[
   z_N=\frac{h_N}{\rho_N(H)}\in1+uK[[u]],\qquad
   \frac{z_N}{\sigma_N(\alpha_p)}
      =\frac{h_N}{\rho_N(h_p)}\in1+uV_p[[u]].
\]

Take $z$ as in Lemma~\ref{lem:units} and put $h=Hz$. Then
\[
 \frac h{h_p}=\frac z{\alpha_p}\in B_p^\times,\qquad
 h,\ \frac fh,\ \frac gh\in\bigcap_p B_p=S .
\]
For every common divisor $a$ of $f,g$ in $S$ we have $a\mid h_p$
in $B_p$ for each $p$. Hence $h/a\in\bigcap_p B_p=S$, proving
that $h=\gcd_S(f,g)$.

For $0\ne a\in S$ put
\[
        \lambda(a)=\deg\operatorname{lm}(a)+\Omega_R(\lc(a)),
\]
where $\Omega_R$ counts prime factors with multiplicity.
Then $\lambda(ab)=\lambda(a)+\lambda(b)$ and $\lambda(a)=0$
exactly for units. Thus every factorization of $a$ into nonunits has
length at most $\lambda(a)$. Hence $S$ is an atomic GCD domain and
therefore a UFD.
\end{proof}

Since $R[[t,s]]=R[[t]][[s]]$, we can now apply Theorem~\ref{th:main}
with $R[[t]]$ in place of $R$. By induction, the power series ring
over $R$ in any finite number of variables is a UFD. Under the
hypotheses of Corollary~\ref{cor:lcm}, we may therefore iterate the
corollary to conclude that adjoining finitely many power series
variables to both $R$ and $B$ preserves LCM-stability.

\end{document}